\documentclass[10pt,a4paper,reqno]{amsart}
\usepackage[T1]{fontenc}
\usepackage{lmodern,amsmath,amssymb,microtype}
\usepackage{needspace}
\DeclareMicrotypeSet[expansion]{latin}{encoding=T1,family=rm*}
\UseMicrotypeSet[expansion]{latin}
\usepackage[a4paper,textwidth=144mm,textheight=215mm,centering]{geometry}
\usepackage[hidelinks]{hyperref}
\hypersetup{pdftitle={Brauer's Problem 41 and character conductors},pdfauthor={Baoyu Zhang}}
\newcommand{\Q}{\mathbb{Q}}
\newcommand{\Z}{\mathbb{Z}}
\newcommand{\F}{\mathbb{F}}
\DeclareMathOperator{\Gal}{Gal}
\DeclareMathOperator{\Irr}{Irr}
\newcommand{\ord}{o}
\newtheorem{main}{Theorem}

\newtheorem{maincor}[main]{Corollary}
\newtheorem{lemma}{Lemma}
\AddToHook{env/lemma/before}{\Needspace{4\baselineskip}}
\title{Brauer's Problem 41 and character conductors}
\author{Baoyu Zhang}
\address{School of Mathematics, University of Birmingham, Birmingham B15 2TT, UK}
\email{baoyuzhang.math@outlook.com}
\date{}
\begin{document}
\begin{abstract}
Let $\chi$ be an irreducible complex character of a finite group $G$, and let
$p$, $q$ and $r$ be distinct primes. Suppose that $\chi$ takes irrational
values in at least two of the three fields $\Q(\sqrt{\pm qr})$, $\Q(\sqrt{\pm pr})$ and
$\Q(\sqrt{\pm pq})$, where the sign under each square root is fixed. Then $G$
has an element of order $pqr$. This gives a direct elementary proof of an
affirmative answer to Brauer's Problem~41, a long-standing question posed
in 1963. More generally, let $\Q(\chi)$ be the field of values of
$\chi$ and let $c(\chi)$ be its conductor. If $K$ is a subfield of
$\Q(\chi)$ and $[K:\Q]$ is a power of a prime, then $G$ has an element
whose order is the conductor of $K$. Every positive divisor of $c(\chi)$
with at most six distinct prime divisors is also the order of an element
of $G$. In particular, Feit's well-known conjecture of 1967 that $G$ has
an element of order $c(\chi)$ holds if $c(\chi)$ has at most six distinct
prime divisors. This paper also proves Feit's conjecture if the Galois
group of $\Q(\chi)$ over $\Q$ has at most one noncyclic Sylow subgroup.
\end{abstract}
\maketitle

\section{Introduction}
Let $p$, $q$ and $r$ be distinct primes. In 1963 Brauer
\cite[Problem~41]{brauer} asked whether a finite group $G$ has an element of
order $pqr$ if an irreducible complex character $\chi$ of $G$ takes irrational
values in each of the fields $\Q(\sqrt{\pm qr})$, $\Q(\sqrt{\pm pr})$ and
$\Q(\sqrt{\pm pq})$. The signs under the three square roots may be chosen
independently.

For a positive integer $m$, let $\zeta_m$ be a primitive $m$th root of unity.
The \emph{conductor} $c(F)$ of a subfield $F$ of a cyclotomic field is the
least positive integer $m$ such that $F\subseteq\Q(\zeta_m)$. Since
$\Q(\zeta_u)\cap\Q(\zeta_v)=\Q(\zeta_{\gcd(u,v)})$ for all positive integers
$u$ and $v$, a positive integer $d$ satisfies $F\subseteq\Q(\zeta_d)$ if and
only if $c(F)$ divides $d$. The \emph{field of values} $\Q(\chi)$ of a
character $\chi$ of a finite group $G$ is the field generated over $\Q$ by the
values of $\chi$. It lies in $\Q(\zeta_e)$, where $e$ is the exponent of $G$.
The \emph{conductor} of $\chi$ is $c(\chi)=c(\Q(\chi))$. We write $\ord(g)$
for the order of an element $g$ of a group.

Let $G$ be a finite group and let $\chi\in\Irr(G)$. Brauer
\cite[Corollary~1]{brauer64} attributed the following result to Blichfeldt
\cite{blichfeldt} and Burnside \cite[Chapter~XVI, Theorem~X]{burnside}, and
gave another proof of it. If $g_1,\dots,g_k\in G$ and the conductors of the
fields $\Q(\chi(g_1)),\dots,\Q(\chi(g_k))$ are powers
$p_1^{a_1},\dots,p_k^{a_k}$ of distinct primes, then $G$ has an element of
order $p_1^{a_1}\cdots p_k^{a_k}$. Brauer \cite[Corollary~2]{brauer64}
stated that the same conclusion holds if these conductors are pairwise
coprime and each $p_i^{a_i}$ is a prime power dividing the $i$th conductor. By
\cite[Corollary~3]{brauer64}, $G$ also has an element whose order is the
product of the prime powers that exactly divide $c(\chi)$ and are not primes.
As Ferguson and Turull \cite{ft} noted, Brauer's methods in
\cite{brauer64} also show that every divisor of $c(\chi)$ with at most two
distinct prime divisors is the order of an element of $G$. By
\cite[Proposition~1]{ft}, the same holds for a divisor with three distinct
prime divisors if it is divisible by the square of an odd prime.

The squarefree order $pqr$ in Brauer's Problem~41 does not satisfy this
sufficient condition. The fields
$\Q(\sqrt{\pm qr})$, $\Q(\sqrt{\pm pr})$ and $\Q(\sqrt{\pm pq})$ are
quadratic, and their conductors are divisible by $qr$, $pr$ and $pq$,
respectively. Hence these conductors are not prime powers, and any two of
them have a common prime divisor. Moreover, a prime among $p$, $q$ and $r$
that divides $c(\chi)$ only once does not divide the order of the element
whose existence Brauer \cite[Corollary~3]{brauer64} proved.

Feit \cite[p.~41]{feit67} asked in 1967 whether $G$ has an element of order
$c(\chi)$ and restated the question in \cite[3.2(b)]{feit80}. This question
is known as Feit's conjecture. It implies an affirmative answer to Brauer's
Problem~41, since $pqr$ divides $c(\chi)$ under its hypothesis. Feit's
conjecture holds for groups of odd order by a theorem of Gow \cite{gow}. Let
$p_1,\dots,p_t$ be the primes that divide $c(\chi)$ only once. Amit and
Chillag \cite[Theorem~2.2]{achouston} proved Feit's conjecture for $\chi$
if there are primes $s_1,\dots,s_t$, all equal or pairwise distinct, such
that each $s_i$ divides $p_i-1$ but does not
divide $|G|$. Their result contains Gow's theorem and the case of
\cite[Corollary~3]{brauer64} in which no prime divides $c(\chi)$ only once.
Feit's conjecture was
proved for solvable
groups independently by Amit and Chillag \cite{ac} and by Ferguson and Turull
\cite{ftfeit}. Ferguson and Turull
\cite{ft} asked whether the divisors of $c(\chi)$ with at most three
distinct prime divisors are orders of elements of $G$.

Boltje, Kleshchev, Navarro and Tiep \cite{bknt} proved that Feit's conjecture
holds for $G$ if every nonabelian simple group involved in $G$ satisfies
their inductive Feit condition. They also conjectured that the restriction
of $\chi$ to some subgroup of $G$ has a linear constituent of order
$c(\chi)$, and they proved this for solvable groups. Boltje and Navarro
\cite{bn} used the canonical Brauer induction formula to give a criterion
in terms of Adams operations for the existence of such a constituent.
Moreover, they showed that it exists if and only if
$\mathcal{X}(g)$ has
an eigenvalue of order $c(\chi)$ for some $g\in G$, where $\mathcal{X}$ is a
representation of $G$ affording $\chi$.

We first give a direct elementary proof that the answer to Brauer's
Problem~41 is affirmative. The proof uses Brauer's induction theorem and the
Galois action on the characters of $G$.

\begin{main}\label{thm:power}
Let $G$ be a finite group, let $\chi\in\Irr(G)$, and let $K$ be a subfield of
$\Q(\chi)$. Suppose that $[K:\Q]$ is a power of a prime. Then there is an
element $h\in G$ such that $K\subseteq\Q(\zeta_{\ord(h)})$.
\end{main}

Equivalently, $c(K)$ divides $\ord(h)$ for some $h\in G$, and then a power of
$h$ has order $c(K)$.

\begin{maincor}\label{cor:brauer}
Let $G$ be a finite group, let $\chi\in\Irr(G)$, let $p$, $q$ and $r$ be
distinct primes, and let $\varepsilon_1,\varepsilon_2,\varepsilon_3\in\{1,-1\}$.
Suppose that $\chi$ takes irrational values in at least two of the three fields
$\Q(\sqrt{\varepsilon_1qr})$, $\Q(\sqrt{\varepsilon_2pr})$ and
$\Q(\sqrt{\varepsilon_3pq})$. Then $G$ has an element of order $pqr$.
\end{maincor}

The hypothesis of Corollary~\ref{cor:brauer} is weaker than that of Brauer's
Problem~41, which assumes irrational values in all three fields. In
Theorem~\ref{thm:power}, the conductor $c(K)$ may have any number of prime
divisors. For $[K:\Q]=2$, an element of order $c(K)$ can also be obtained from
a theorem of Brauer \cite[Theorem~2]{brauer64}. By this theorem, if
$\theta_1,\dots,\theta_k\in\Gal(\Q(\chi)/\Q)$ and no product of an odd number
of distinct $\theta_i$ fixes $\chi$, then there is $g\in G$ with
$\theta_i(\chi(g))\ne\chi(g)$ for every $i$. Now let
$\theta_1,\dots,\theta_k$ be all the automorphisms in $\Gal(\Q(\chi)/\Q)$
that are nontrivial on $K$.
As $[K:\Q]=2$, every product of an odd number of distinct $\theta_i$ is
nontrivial on $K$, and therefore does not fix $\chi$. By this theorem, there is
$g\in G$ such that no $\theta_i$ fixes $\chi(g)$. Hence every automorphism
of $\Q(\chi)$ over $\Q$ that fixes $\chi(g)$ is trivial on $K$, and
$K\subseteq\Q(\chi(g))\subseteq\Q(\zeta_{\ord(g)})$. Then $c(K)$ divides
$\ord(g)$, and a power of $g$ has order $c(K)$. Ferguson and Turull
\cite[Lemma~7]{ft} used this theorem of Brauer to prove Feit's conjecture for
$\chi$ when $[\Q(\chi):\Q]\le2$.

In Corollary~\ref{cor:eigen} of Section~\ref{sec:eigen}, we deduce from the
proof of Theorem~\ref{thm:power} that, for every $K$ as in Theorem~\ref{thm:power},
some matrix of a representation of $G$
affording $\chi$ has an eigenvalue of order $c(K)$. Theorem~\ref{thm:six}
in Section~\ref{sec:ring} states the same for every divisor of $c(\chi)$
with at most six distinct prime divisors. By Theorem~\ref{thm:sylow},
there is such an eigenvalue of order $c(\chi)$ itself if
$\Gal(\Q(\chi)/\Q)$ has at most one noncyclic
Sylow subgroup.

Brauer \cite{brauer64} studied the Galois conjugates of $\chi$ by
means of the integral group ring of $\Gal(\Q(\chi)/\Q)$.
In Section~\ref{sec:ring} we express the proof of Theorem~\ref{thm:power}
in this ring. There we use the ring homomorphism that sends each element of
the Galois group to $1$ in the field with $\ell$ elements, where $\ell$ is a
prime such that $[K:\Q]$ is a power of $\ell$. For Theorems~\ref{thm:six}
and~\ref{thm:sylow} we work directly in the integral group ring.

\section{Proofs of Theorem~\ref{thm:power} and Corollary~\ref{cor:brauer}}
Throughout the rest of the paper, $G$ is a finite group, $\chi\in\Irr(G)$, $e$
is the exponent of $G$, and $\Gamma=\Gal(\Q(\zeta_e)/\Q)$. For
$\sigma\in\Gamma$ and a class function $\psi$ on a subgroup $H$ of $G$ with
values in $\Q(\zeta_e)$, let $\psi^\sigma$ be the class function
$x\mapsto\sigma(\psi(x))$ on $H$. By the formula for induced characters,
$(\psi^G)^\sigma=(\psi^\sigma)^G$. If $\mu$ is a linear character of a
subgroup of $H$, then so is $\mu^\sigma$, and
$(\mu^H)^\sigma=(\mu^\sigma)^H$, again by the formula for induced characters.
By Brauer's induction theorem, every virtual character of
$H$ is an integral linear combination of characters induced from linear
characters of subgroups of $H$.
Hence $\psi^\sigma$ is a virtual character if $\psi$ is. Since inner products
of virtual characters are integers and $\sigma$ commutes with complex
conjugation, we have
$\langle\psi_1^\sigma,\psi_2^\sigma\rangle=\langle\psi_1,\psi_2\rangle$ for
virtual characters $\psi_1$ and $\psi_2$ of the same subgroup. In particular,
if $\psi$ is an irreducible character, then so is $\psi^\sigma$, since
$\langle\psi^\sigma,\psi^\sigma\rangle=1$ and $\psi^\sigma(1)=\psi(1)>0$.

\begin{proof}[Proof of Theorem~\ref{thm:power}]
Let $\ell$ be a prime such that $[K:\Q]=\ell^a$ for some $a\geq0$, let
$\Omega=\{\chi^\sigma:\sigma\in\Gamma\}$ and let
$\Theta=\sum_{\psi\in\Omega}\psi$.

\textit{Step~1. The inner product $\langle\chi,\Theta\rangle$ is $1$.}
The elements of $\Omega$ are distinct irreducible characters, one of which
is $\chi$. The assertion follows from the orthogonality of irreducible
characters.

\textit{Step~2. There is a linear character $\lambda$ of a subgroup $H$ of
$G$ such that $\langle\lambda^G,\Theta\rangle$ is prime to $\ell$.}
By Brauer's induction theorem, we have $\chi=\sum_i b_i\lambda_i^G$,
where the $b_i$ are integers and the $\lambda_i$ are linear characters of
subgroups $H_i$ of $G$. Taking the inner product with $\Theta$ and using
Step~1, we obtain $\sum_i b_i\langle\lambda_i^G,\Theta\rangle=1$.
Hence at least one of the integers $\langle\lambda_i^G,\Theta\rangle$ is
prime to $\ell$. Fix such an $i$, and let $H=H_i$ and $\lambda=\lambda_i$.
Let $d$ be the order of $\lambda$. Since $d$ divides $e$, we may define
$U=\Gal(\Q(\zeta_e)/\Q(\zeta_d))$.

\textit{Step~3. The multiplicities $m_\psi=\langle\lambda^G,\psi\rangle$
are constant on each $U$-orbit on $\Omega$.}
The values of $\lambda$ lie in $\Q(\zeta_d)$. Hence every $u\in U$ fixes
$\lambda$ and $\lambda^G$. For every $\psi\in\Omega$, we have
\[
m_{\psi^u}=\langle\lambda^G,\psi^u\rangle
=\langle(\lambda^G)^u,\psi^u\rangle
=\langle\lambda^G,\psi\rangle=m_\psi.
\]

\textit{Step~4. All $U$-orbits on $\Omega$ have the same size $w$, and $w$
is prime to $\ell$.}
Since $\Gamma$ is abelian, for every $\sigma\in\Gamma$ the map
$\psi\mapsto\psi^\sigma$ sends the $U$-orbit of $\chi$ bijectively onto
the $U$-orbit of $\chi^\sigma$. Hence all these orbits have the same size $w$.
By Step~3,
\[
\langle\lambda^G,\Theta\rangle
=\sum_{\psi\in\Omega}m_\psi
=w\sum_{\mathcal{O}}m_{\mathcal{O}},
\]
where $\mathcal{O}$ runs over the $U$-orbits on $\Omega$ and
$m_{\mathcal{O}}$ is the common multiplicity on $\mathcal{O}$. Thus $w$
divides $\langle\lambda^G,\Theta\rangle$, which is prime to $\ell$ by Step~2.

\textit{Step~5. Every element of $U$ fixes every element of $K$.}
Since $\Gamma$ is abelian, both $\Q(\chi)$ and $K$ are Galois over $\Q$.
Let $J$ and $J_K$ be the groups of restrictions of the elements of $U$ to
$\Q(\chi)$ and $K$, respectively. Two elements of $U$ have the same action
on $\chi$ if and only if they agree on $\Q(\chi)$. Hence $|J|=w$.
Since $K\subseteq\Q(\chi)$, restriction induces a surjective homomorphism
$J\to J_K$. Thus $|J_K|\mid w$ and $|J_K|\mid [K:\Q]=\ell^a$.
By Step~4, $J_K=1$. Consequently, $K\subseteq\Q(\zeta_d)$.

\textit{Step~6. There is an element $h\in H$ such that
$K\subseteq\Q(\zeta_{\ord(h)})$.}
Choose $h\in H$ such that $\lambda(h)$ has order $d$. Then $d\mid\ord(h)$.
By Step~5, $K\subseteq\Q(\zeta_d)\subseteq\Q(\zeta_{\ord(h)})$.
\end{proof}

\begin{proof}[Proof of Corollary~\ref{cor:brauer}]
The integers $\varepsilon_1qr$, $\varepsilon_2pr$ and $\varepsilon_3pq$ are
distinct and squarefree. Hence they define distinct quadratic fields. For a
squarefree integer $D\ne1$, the conductor of $\Q(\sqrt{D})$ is $|D|$ if
$D\equiv1\pmod 4$ and $|4D|$ otherwise. Thus the conductors of the three
fields are divisible by $qr$, $pr$ and $pq$, respectively.

An irrational element of a quadratic field generates it. Hence $\Q(\chi)$
contains at least two of the three fields. Choose two of them in $\Q(\chi)$
and let $K$ be their compositum. Then $K$ is a subfield of $\Q(\chi)$ of
degree~$4$ over $\Q$. Since both fields lie in
$\Q(\zeta_{c(K)})$, their conductors divide $c(K)$. Any two of $qr$,
$pr$ and $pq$ have least common multiple $pqr$. Therefore $pqr$ divides
$c(K)$. By Theorem~\ref{thm:power}, there is an element $h\in G$ with
$K\subseteq\Q(\zeta_{\ord(h)})$. Then $c(K)$ divides $\ord(h)$, and so does
$pqr$. Consequently, a power of $h$ has order $pqr$.
\end{proof}

\section{Eigenvalues}\label{sec:eigen}
From now on, let $\mathcal{X}$ be a complex representation of $G$ affording
$\chi$. The following lemma is an immediate consequence of
\cite[Remark~2.3 and Theorem~B(c)]{bn}. We include a direct proof.

\begin{lemma}\label{lem:constituent}
Let $\lambda$ be a linear character of a subgroup $H$ of $G$, let $d$ be the
order of $\lambda$, and suppose that $\langle\lambda^G,\chi^\rho\rangle\ne0$
for some $\rho\in\Gamma$. Then, for every positive divisor $m$ of $d$, there
is an element $g\in G$ such that $\mathcal{X}(g)$ has an eigenvalue of
order~$m$.
\end{lemma}

\begin{proof}
By Frobenius reciprocity, $\lambda$ is a constituent of the restriction of
$\chi^\rho$ to $H$. Applying $\rho^{-1}$, we see that
$\mu=\lambda^{\rho^{-1}}$ is a linear constituent of the restriction of $\chi$
to $H$, and $\mu$ also has order $d$. Choose $h\in H$ such that $\mu(h)$ has
order $d$. Then $\mu(h)$ is an eigenvalue of $\mathcal{X}(h)$. Hence
$\mu(h)^{d/m}$ has order $m$ and is an eigenvalue of $\mathcal{X}(h^{d/m})$.
\end{proof}

We now apply Lemma~\ref{lem:constituent} to the linear character chosen in
Step~2 of the proof of Theorem~\ref{thm:power}.

\begin{maincor}\label{cor:eigen}
Let $G$ be a finite group, let $\chi\in\Irr(G)$, let $\mathcal{X}$ be a
complex representation of $G$ affording $\chi$, and let $K$ be a subfield
of $\Q(\chi)$. Suppose that $[K:\Q]$ is a power of a prime. Then
$\mathcal{X}(g)$ has an eigenvalue of order $c(K)$ for some $g\in G$. In
particular, $G$ has an element of order $c(K)$.
\end{maincor}

\begin{proof}
By Steps~2 and~5 of the proof of Theorem~\ref{thm:power}, there is a linear
character $\lambda$ of a subgroup $H$ of $G$ such that
$\langle\lambda^G,\Theta\rangle\ne0$ and $K\subseteq\Q(\zeta_d)$, where $d$
is the order of $\lambda$. Thus $c(K)$ divides $d$. Since $\Theta$ is the
sum of the distinct Galois conjugates of $\chi$, we have
$\langle\lambda^G,\chi^\rho\rangle\ne0$ for some $\rho\in\Gamma$. By
Lemma~\ref{lem:constituent} with $m=c(K)$, the matrix $\mathcal{X}(g)$ has an
eigenvalue of order $c(K)$ for some $g\in G$. This order divides $\ord(g)$,
and a power of $g$ has order $c(K)$.
\end{proof}

\section{The group ring}\label{sec:ring}
Let $A=\Gal(\Q(\chi)/\Q)$. As $\Q(\chi)\subseteq\Q(\zeta_e)$, the extension
$\Q(\chi)/\Q$ is Galois and $A$ is abelian. Restriction maps $\Gamma$
onto $A$. For $t\in A$, let $\chi^t$ be the class function
$x\mapsto t(\chi(x))$ on $G$, obtained by applying the field automorphism $t$
to each value of $\chi$. If $\sigma\in\Gamma$ has restriction
$t$ to $\Q(\chi)$, then $\chi^t=\chi^\sigma$, and hence $\chi^t$ is an
irreducible character. Since $\Q(\chi)$ is generated by the
values of $\chi$, the irreducible characters $\chi^t$ with $t\in A$ are
distinct, and they form the orbit $\Omega$ of $\chi$ under $\Gamma$. Let
$\psi$ be a virtual character of $G$ and write
$V(\psi)=\sum_{t\in A}\langle\psi,\chi^t\rangle\,t\in\Z A$. By the
orthogonality of irreducible characters, $V(\chi)=1$. Let $\sigma\in\Gamma$
have restriction $\tau$ to $\Q(\chi)$. Then $\chi^t=(\chi^{t\tau^{-1}})^\sigma$
for every $t\in A$. As $\sigma$ preserves inner products of virtual
characters, it follows that
$\langle\psi^\sigma,\chi^t\rangle=\langle\psi,\chi^{t\tau^{-1}}\rangle$. Hence
$V(\psi^\sigma)=\tau V(\psi)$.

For a subgroup $W$ of a finite group $B$, the \emph{norm element} of $W$
is $N_W=\sum_{y\in W}y\in\Z B$. If $B$ is abelian and $x\in\Z B$ satisfies
$yx=x$ for every $y\in W$, then the coefficients of $x$ are constant on the
cosets of $W$, and hence $x\in N_W\Z B$.

We now express the proof of Theorem~\ref{thm:power} in terms of $\Z A$.
Writing $\chi=\sum_i b_i\lambda_i^G$ as in Step~2, we obtain
$1=V(\chi)=\sum_ib_iV(\lambda_i^G)$. The sum of the coefficients of
$V(\lambda_i^G)$ is $\langle\lambda_i^G,\Theta\rangle$, where $\Theta$ is the
sum of the distinct Galois conjugates of $\chi$.
For each $i$, let $d_i$ be the order of $\lambda_i$, let
$U_i=\Gal(\Q(\zeta_e)/\Q(\zeta_{d_i}))$ and let $J_i$ be the group of
restrictions of the elements of $U_i$ to $\Q(\chi)$. As in Step~3, every
element of $U_i$ fixes $\lambda_i^G$. Hence multiplication by every element
of $J_i$ fixes $V(\lambda_i^G)$, and therefore $V(\lambda_i^G)\in N_{J_i}\Z A$.
Thus the sum of its coefficients is divisible by $|J_i|$, the common size
of the $U_i$-orbits on $\Omega$, as in Steps~4 and~5.

Let $K$ be a subfield of $\Q(\chi)$ such that $[K:\Q]$ is a power of a
prime $\ell$. The ring homomorphism $\Z A\to\F_\ell$ that maps every element
of $A$ to $1$ sends $V(\lambda_i^G)$ to $\langle\lambda_i^G,\Theta\rangle$
modulo $\ell$. Since $1=\sum_i b_iV(\lambda_i^G)$, at least one
$V(\lambda_i^G)$ has nonzero image, as in Step~2. Fix such an $i$. Then the image
of $N_{J_i}$ is also nonzero. This image is $|J_i|\cdot1$, and hence
$\ell$ does not divide $|J_i|$. As in Step~5, it follows that
$K\subseteq\Q(\zeta_{d_i})$.

We prove the following two results.

\begin{main}\label{thm:six}
Let $G$ be a finite group, let $\chi\in\Irr(G)$, let $\mathcal{X}$ be a
complex representation of $G$ affording $\chi$, and let $n$ be a positive
divisor of $c(\chi)$. Suppose that $n$ has at most six distinct prime
divisors. Then $\mathcal{X}(g)$ has an eigenvalue of order $n$ for some
$g\in G$. In particular, $G$ has an element of order $n$.
\end{main}

\begin{main}\label{thm:sylow}
Let $G$ be a finite group, let $\chi\in\Irr(G)$, and let $\mathcal{X}$ be a
complex representation of $G$ affording $\chi$. Suppose that
$\Gal(\Q(\chi)/\Q)$ has at most one noncyclic Sylow subgroup. Then
$\mathcal{X}(g)$ has an eigenvalue of order $c(\chi)$ for some $g\in G$. In
particular, $G$ has an element of order $c(\chi)$.
\end{main}

The proof of Theorems~\ref{thm:six} and~\ref{thm:sylow} extends the
argument of Steps~1 to~4 of the proof of Theorem~\ref{thm:power}.
Because of their hypotheses on
$n$ and on $A$, respectively, neither of them contains
Theorem~\ref{thm:power}. By Theorem~\ref{thm:six}, the question of Ferguson
and Turull \cite[Problem~B]{ft} has an affirmative answer.
Theorem~\ref{thm:six} with $n=c(\chi)$ proves Feit's conjecture for $\chi$
if $c(\chi)$ has at most six distinct prime divisors. Theorem~\ref{thm:sylow}
proves it if $A$ has at most one noncyclic Sylow subgroup.
In both cases, $\mathcal{X}(g)$ has an eigenvalue of order $c(\chi)$ for
some $g\in G$. Hence, by \cite[Corollary~C]{bn}, the conjecture of Boltje,
Kleshchev, Navarro and Tiep \cite[Conjecture~E]{bknt} holds for $\chi$.

If $\mathcal{X}(g)$ has an eigenvalue of order $n$, then $n$ divides
$\ord(g)$ and a power of $g$ has order $n$. Thus it suffices to prove
the first conclusion of each of Theorems~\ref{thm:six} and~\ref{thm:sylow}.
For a positive divisor $n$
of $c(\chi)$ and a prime divisor $s$ of $n$, let $s^a$ be the largest power of
$s$ dividing $n$. Let $M_s$ be the product of $s^{a-1}$ and the largest
divisor of $e$ prime to $s$. Brauer used the fields $\Q(\zeta_{M_s})$, with
$|G|$ in place of $e$, in the proof of \cite[Corollary~1]{brauer64}. Boltje and
Navarro \cite[Theorem~B(a)]{bn} also use the integer $M_s$ and denote it by
$n(\{s\})$. Since $s^a$ divides $c(\chi)$ and $c(\chi)$ divides $e$, the
integer $M_s$ divides $e$. Let $I_s$ be the group of restrictions to $\Q(\chi)$
of the elements of $\Gal(\Q(\zeta_e)/\Q(\zeta_{M_s}))$. Both $M_s$ and $I_s$
depend on $n$. If $I_s$ were trivial, then $\Q(\chi)$ would lie in
$\Q(\zeta_{M_s})$, and $c(\chi)$ would divide $M_s$. This is impossible, since
$s^a$ divides $c(\chi)$ but not $M_s$. Hence $I_s\ne1$.

\begin{lemma}\label{lem:orbit}
Let $n$ be a positive divisor of $c(\chi)$, and suppose that $\mathcal{X}(g)$
has no eigenvalue of order $n$ for any $g\in G$. Then
$1\in\sum_sN_{I_s}\Z A$, where $s$ runs over the prime divisors of $n$.
\end{lemma}

\begin{proof}
By Brauer's induction theorem, write $\chi=\sum_ib_i\lambda_i^G$, where the
$b_i$ are integers and the $\lambda_i$ are linear characters of subgroups
$H_i$ of $G$. Then
$1=V(\chi)=\sum_ib_iV(\lambda_i^G)$. Let $i$ be an index with
$V(\lambda_i^G)\ne0$, let $\lambda=\lambda_i$ and $H=H_i$, and let $d$ be the
order of $\lambda$. Then
$\langle\lambda^G,\chi^t\rangle\ne0$ for some $t\in A$. Choose $\rho\in\Gamma$
with restriction $t$ to $\Q(\chi)$. Then $\chi^\rho=\chi^t$, and hence
$\langle\lambda^G,\chi^\rho\rangle\ne0$. If $n$ divided $d$, then
$\mathcal{X}(g)$ would have an eigenvalue of order $n$ for some $g\in G$ by
Lemma~\ref{lem:constituent}, contrary to the hypothesis.
Hence $s^a$ does not divide $d$ for some prime divisor $s$ of $n$. Since $d$
divides the exponent of $H$, it divides $e$, and therefore $d$ divides $M_s$.
The values of $\lambda$ lie in $\Q(\zeta_d)\subseteq\Q(\zeta_{M_s})$. Hence
every element of $\Gal(\Q(\zeta_e)/\Q(\zeta_{M_s}))$ fixes $\lambda$ and also
$\lambda^G$. Since $V(\psi^\sigma)=\tau V(\psi)$ for every virtual character
$\psi$ of $G$ and every $\sigma\in\Gamma$ with restriction $\tau$ to
$\Q(\chi)$, the element $V(\lambda^G)$ is fixed under multiplication by
every element of
$I_s$. It therefore lies in $N_{I_s}\Z A$. This holds for every $i$ with
$V(\lambda_i^G)\ne0$, and summing over $i$ gives $1\in\sum_sN_{I_s}\Z A$.
\end{proof}

Brauer used products of the elements $1-t$ of $\Z A$ with $t\in A$ in the
proof of \cite[Theorem~2]{brauer64}. For each prime divisor $s$ of
$f=c(\chi)$, let $\gamma_s$ be a generator of the cyclic group
$\Gal(\Q(\zeta_f)/\Q(\zeta_{f/s}))$. In the proof of
\cite[Proposition~2]{ac}, Amit and Chillag used products of the elements
$\gamma_s-1$ in the integral group ring of $\Gal(\Q(\zeta_f)/\Q)$. The
statement and proof of Lemma~\ref{lem:orbit} use norm elements instead.
By Biasse, Fieker, Hofmann and Page \cite[Theorem~2.28(1)(a)]{bfhp}, the
norm elements of all nontrivial subgroups of a finite abelian group $B$
generate $\Z B$ as an ideal if and only if $B$ has at least two noncyclic
Sylow subgroups. We use the following lemma for Theorems~\ref{thm:six}
and~\ref{thm:sylow}. In its proof we establish this criterion directly
and determine the least number of subgroups needed. For a related
counting argument with ordinary linear characters, see
\cite[Lemma~14.24]{zhang}.

\begin{lemma}\label{lem:six}
Let $B$ be a finite abelian group. Then the following hold.
\begin{enumerate}
\item[\textup{(i)}] If the norm elements of nontrivial subgroups
$W_1,\dots,W_k$ of $B$ generate $\Z B$ as an ideal, then $k\ge7$ and $B$
has at least two noncyclic Sylow subgroups.
\item[\textup{(ii)}] If $B$ has at least two noncyclic Sylow subgroups,
then the least number of nontrivial subgroups of $B$ whose norm elements
generate $\Z B$ as an ideal is $p+q+2$, where $p<q$ are the two smallest
primes for which the Sylow subgroups of $B$ are noncyclic.
\end{enumerate}
\end{lemma}

\begin{proof}
Suppose that the norm elements of nontrivial subgroups $W_1,\dots,W_k$ of $B$
generate $\Z B$ as an ideal. For each $i$, choose a subgroup $L_i$ of $W_i$
of prime order. Since $W_i$ is a disjoint union of cosets of $L_i$, we
have $N_{W_i}\in N_{L_i}\Z B$. Thus the $N_{L_i}$ also generate $\Z B$ as an
ideal.

For each prime $s$, let $B_s$ be the Sylow $s$-subgroup of $B$ and let $k_s$
be the number of distinct subgroups of order $s$ among the $L_i$. We claim
that $k_s\ge s+1$ for at least two primes $s$.
Suppose otherwise. Choose a prime $\ell$ such that $k_s\le s$ for all
$s\ne\ell$. For each $s\ne\ell$ with $k_s>0$, let $D_s$ be the subgroup
generated by the $L_i$ of order $s$. Choose $H_s\le D_s$ maximal subject to
containing none of these $L_i$.

We have $|D_s:H_s|=s$. Indeed, $H_s$ is a proper subgroup of $D_s$, since
$k_s>0$ and $H_s$ contains none of the $L_i$ of order $s$. Moreover,
$D_s$ is elementary abelian, as $B$ is abelian and $D_s$ is generated by
elements of order $s$. If the index were
greater than $s$, then $D_s/H_s$ would contain a subgroup isomorphic to
$C_s\times C_s$ and hence at least $s+1$ subgroups of order $s$. By
maximality of $H_s$, the inverse image of each of them contains some $L_i$
of order $s$. Each of these subgroups of $D_s/H_s$ is therefore the image
of such an $L_i$, contrary to $k_s\le s$.

Choose $x_s\in D_s\setminus H_s$ and let $Y_s=(1-x_s)N_{H_s}$. For every
$L_i$ of order $s$ we have $H_sL_i=D_s$ and $H_s\cap L_i=1$. Thus
$Y_sN_{L_i}=(1-x_s)N_{D_s}=0$.

Let $Y=N_{B_\ell}\prod_{s\ne\ell,\,k_s>0}Y_s$. The coefficient of the identity
is $1$ in $N_{B_\ell}$ and in each $Y_s$, since $x_s\notin H_s$. It is
therefore $1$ in $Y$, as the factors belong to the group rings of distinct
Sylow subgroups of the abelian group $B$.
If $|L_i|=\ell$, then $L_i\le B_\ell$ and $YN_{L_i}=\ell Y$. Otherwise
$YN_{L_i}=0$. Multiplying $1=\sum_i a_iN_{L_i}$, where $a_i\in\Z B$, by $Y$
gives $Y\in\ell\Z B$, a contradiction. This proves the claim.

For two such primes $s_1<s_2$ we have
$k\ge k_{s_1}+k_{s_2}\ge s_1+s_2+2\ge7$. Both $B_{s_1}$ and $B_{s_2}$ are
noncyclic, since a cyclic group has at most one subgroup of each order.
This proves \textup{(i)}. Now let $p<q$ be as in \textup{(ii)}. As
$s_1<s_2$, we have $s_1\ge p$ and $s_2\ge q$ by the definition of $p$
and $q$. Hence $k\ge p+q+2$.

We now show that $p+q+2$ subgroups suffice.
For each $s\in\{p,q\}$, the noncyclic abelian group $B_s$ contains a subgroup
$E_s\cong C_s\times C_s$. Each nonidentity element of $E_s$ belongs to
exactly one of its $s+1$ subgroups of order $s$. Hence
\[
\sum_{\substack{L\le E_s\\ |L|=s}} N_L=s+N_{E_s}
\]
as in \cite[Example~2.3]{bfhp}. Since $N_{E_s}\in N_L\Z B$ for each such
$L$, the ideal generated by these $N_L$ contains $s$.
The ideal generated by the norm elements of all $(p+1)+(q+1)$ subgroups
therefore contains $p$ and $q$, and hence $1$.
\end{proof}

By Lemma~\ref{lem:six}\textup{(ii)} with $p=2$ and $q=3$, the bound
$k\ge7$ in part~\textup{(i)} is attained for $B=C_2\times C_2\times C_3\times C_3$.

\begin{proof}[Proof of Theorems~\ref{thm:six} and~\ref{thm:sylow}]
For Theorem~\ref{thm:sylow}, let $n=c(\chi)$. If $n=1$, then
$\mathcal{X}(1)$ has the eigenvalue~$1$. Suppose that $n>1$ and that
$\mathcal{X}(g)$ has no eigenvalue of order $n$ for any $g\in G$.
By Lemma~\ref{lem:orbit}, the norm elements of the nontrivial subgroups
$I_s$, where $s$ runs over the prime divisors of $n$, generate $\Z A$ as
an ideal. It follows from Lemma~\ref{lem:six}\textup{(i)} that $n$ has at
least seven distinct prime divisors and $A$ has at least two noncyclic
Sylow subgroups. This contradicts the hypothesis on $n$ in
Theorem~\ref{thm:six} and the hypothesis on $A$ in Theorem~\ref{thm:sylow}.
\end{proof}

\section*{Acknowledgements}

ChatGPT found a preliminary version of the direct proof of Brauer's
Problem~41 while revisiting a candidate proof of Feit's conjecture.
I demonstrated the proof on the blackboard during my talk `New
perspectives on proofs in the representation theory of finite groups'
at the Heilbronn Algebra Seminar at the University of Manchester on
1 December 2026. I am grateful for the invitation and hospitality, and
the stimulating discussions and questions during and after the talk
gave me more ideas about how to write up this paper.

The repository~\cite{zhang} contains a guided explanation of the
manuscript at an undergraduate level. The same repository also contains
an unconditional formalisation in Lean of the results in the manuscript.
Formalisation generally gives us a clear picture of what the underlying
mathematical structure of a result looks like and hence a better
understanding of the mathematics.


\begin{thebibliography}{10}
\bibitem{achouston} G. Amit and D. Chillag, {\it Character values, conjugacy
classes and a problem of Feit}, Houston J. Math. \textbf{12} (1986), 1--9.
\bibitem{ac} G. Amit and D. Chillag, {\it On a question of Feit concerning
character values of finite solvable groups}, Pacific J. Math. \textbf{122}
(1986), 257--261.
\bibitem{bfhp} J.-F. Biasse, C. Fieker, T. Hofmann and A. Page, {\it Norm
relations and computational problems in number fields}, J. Lond. Math. Soc.
(2) \textbf{105} (2022), 2373--2414.
\bibitem{blichfeldt} H.~F. Blichfeldt, {\it On the order of linear homogeneous
groups (second paper)}, Trans. Amer. Math. Soc. \textbf{5} (1904), 310--325.
\bibitem{bknt} R. Boltje, A. Kleshchev, G. Navarro and P.~H. Tiep,
{\it A reduction theorem for the Feit conjecture}, J. Eur. Math. Soc.,
published online 2025.
\bibitem{bn} R. Boltje and G. Navarro, {\it Feit's Conjecture, the canonical
Brauer induction formula, and Adams operations}, arXiv:2510.03179v1, 2025.
\bibitem{brauer} R. Brauer, {\it Representations of finite groups}, in
{\it Lectures on Modern Mathematics}, Vol.~I (T.~L. Saaty, ed.), Wiley, New
York, 1963, 133--175.
\bibitem{brauer64} R. Brauer, {\it A note on theorems of Burnside and
Blichfeldt}, Proc. Amer. Math. Soc. \textbf{15} (1964), 31--34.
\bibitem{burnside} W. Burnside, {\it Theory of Groups of Finite Order}, 2nd ed.,
Cambridge University Press, Cambridge, 1911.
\bibitem{feit67} W. Feit, {\it Characters of Finite Groups}, Mathematics
Lecture Notes, W.~A. Benjamin, New York, 1967.
\bibitem{feit80} W. Feit, {\it Some consequences of the classification of
finite simple groups}, in {\it The Santa Cruz Conference on Finite Groups}
(B. Cooperstein and G. Mason, eds.), Proc. Sympos. Pure Math. \textbf{37},
Amer. Math. Soc., Providence, RI, 1980, 175--181.
\bibitem{ft} P.~A. Ferguson and A. Turull, {\it On a question of Brauer},
Arch. Math. (Basel) \textbf{46} (1986), 393--401.
\bibitem{ftfeit} P.~A. Ferguson and A. Turull, {\it On a question of Feit},
Proc. Amer. Math. Soc. \textbf{97} (1986), 21--22.
\bibitem{gow} R. Gow, {\it Character values of groups of odd order and a
question of Feit}, J. Algebra \textbf{68} (1981), 75--78.
\bibitem{zhang} B. Zhang, {\it Brauer's Problem~41 and the Feit conjecture},
GitHub repository, 2026, available at
\url{https://github.com/BaoyuZhang747/Brauers-Problem-41-and-the-Feit-Conjecture}.
\end{thebibliography}
\end{document}